\documentclass{amsart}
\usepackage[T1]{fontenc}
\usepackage{lmodern}
\usepackage{amssymb}
\usepackage{array}
\usepackage[hidelinks]{hyperref}
\hypersetup{
  pdftitle={The exact fixed point threshold for uniformly Lipschitzian mappings in Hilbert space},
  pdfauthor={Daryl Tingley and Martin Tingley},
  pdfsubject={Metric fixed point theory. A proof using a plane curve.},
  pdfkeywords={uniformly Lipschitzian mapping, invariant mean, fixed point, Hilbert space}
}
\newtheorem{theorem}{Theorem}
\newtheorem{lemma}[theorem]{Lemma}
\newtheorem{proposition}[theorem]{Proposition}
\newcommand{\resultref}[2]{\hyperref[#2]{#1~\ref*{#2}}}
\newcommand{\N}{\mathbb N}
\newcommand{\ip}[2]{\langle #1,#2\rangle}
\newcommand{\norm}[1]{\lVert #1\rVert}
\newcommand{\orbitentry}[3][x]{T^{#2}\!\bigl((1-t)T^{#3}#1+tc\bigr)}

\DeclareMathOperator{\len}{length}

\title[The exact fixed point threshold in Hilbert space]{The exact fixed point threshold for uniformly
Lipschitzian mappings in Hilbert space}
\author{Daryl Tingley}
\author{Martin Tingley}
\date{}
\subjclass[2020]{Primary 47H10. Secondary 47H09}
\keywords{Uniformly Lipschitzian mapping, fixed point, invariant mean, Hilbert space}

\begin{document}
\begin{abstract}
\emergencystretch=1em
Let \(T\) be a uniformly \(k\)-Lipschitzian mapping of a bounded,
nonempty, closed convex subset of a Hilbert space into itself.
We prove that \(T\) has a fixed point whenever \(k<\pi/2\).
Previously, it was not known if \(T\) must have a fixed point for \(\sqrt{2}\leq k<\pi/2\).
Baillon's example shows that the \(\pi/2\) bound is sharp. Given a \(T\)-invariant mean with barycenter
\(c\) and standard deviation \(r\), we construct an invariant mean
with barycenter \(c'\) and standard deviation \(r'\) satisfying
\((r')^2+\lVert c'-c\rVert^2\leq (2kr/\pi)^2\).
The factor \(2/\pi\) comes from a plane curve joining the two coordinate
axes. In Baillon's example the curve is a quarter of the unit circle.
\end{abstract}
\maketitle

\section{Introduction}

A self-map \(T\) of a subset \(K\) of a Hilbert space is
\emph{uniformly \(k\)-Lipschitzian} if
\begin{equation}\label{eq:uniform}
  \norm{T^n x-T^n y}\leq k\norm{x-y}
  \qquad (x,y\in K,\ n\geq 1).
\end{equation}
A fixed point of \(T\) is \(x\in K\) such that \(Tx=x\).

The main result.

\begin{theorem}\label{thm:main}
Let \(K\) be a nonempty bounded closed convex subset of a real
Hilbert space \(H\). If \(T:K\to K\) satisfies \eqref{eq:uniform} for some
\(0\leq k<\pi/2\), then \(T\) has a fixed point in \(K\).
\end{theorem}

Goebel and Kirk (1973)~\cite{goebel-kirk}
proved that \(T\) has a fixed point if \eqref{eq:uniform} holds with
\(k<\sqrt{5}/2\). Lifschitz (1975)~\cite{lifschitz} obtained
the bound \(k<\sqrt{2}\). In the other direction,
Baillon (1978--1979)~\cite[p.~VII.3]{baillon} gave an example on the
positive part of the unit ball of \(\ell^2\) that has no fixed point and
satisfies \eqref{eq:uniform} with \(k=\pi/2\).
Tingley (1984)~\cite{tingley} showed that, under the additional assumption
that \(T\) is noncontractive (\(T\) does not shrink distances), \(T\) has a
fixed point whenever it satisfies \eqref{eq:uniform} with \(k<\pi/2\).

The question of the sharp constant was raised by Goebel and Kirk
(1973)~\cite{goebel-kirk} in their original paper. Goebel, Kirk and Thele
(1974)~\cite{goebel-kirk-thele} asked how large the
constant could be, as did Downing and Ray (1982)~\cite{downing-ray}
for left reversible semigroups. G\'ornicki (1987)~\cite[Problem~1]{gornicki-1987}
asked explicitly whether the fixed point theorem holds for
\(\sqrt{2}\leq k<\pi/2\). Llorens-Fuster (2004)~\cite{llorens-2004}
and G\'ornicki (2009)~\cite{gornicki-2009} again described this
interval as open. Goebel (2012)~\cite[Problem~20]{goebel-workshop}
asked whether the lower bound is sharp. Bolibok, Goebel and Kirk
(2012)~\cite{bolibok-goebel-kirk} recorded both bounds, and
Ferrer and Llorens-Fuster (2018)~\cite[Remark~1]{ferrer-llorens}
asked how far the lower bound could be improved.
Esp\'inola, Jap\'on and Souza (2024) record the gap between these bounds
in \cite{espinola}.

Here we focus on the
basic fixed point problem for a single uniformly Lipschitzian mapping
\(T\) and its iterates in a real
Hilbert space. Our AI-assisted analysis suggests that the method extends readily
to other settings, such as complex Hilbert spaces, \(\mathrm{CAT}(0)\)
spaces, and various semigroups of mappings.

Our AI-assisted proof parallels Tingley's 1984 argument for noncontractive mappings~\cite{tingley}. That proof used Chebyshev radii and centers.
This proof uses invariant means and their standard deviations,
discussed in Section~\ref{sec:invariant-means}.
In the 1984 paper, a construction very much like \(F_t(n,x)\) below was used to find a new center with a smaller
Chebyshev radius, rather than a new barycenter with smaller standard deviation.
Lemma~3.10 of that paper gives essentially the same
geometric estimate as \resultref{Lemma}{lem:curve} below and was used in a similar way.

\subsection*{Use of AI}
We used OpenAI's 6.2 Astra model substantially in developing the proof
and preparing the manuscript. The first draft of this paper is dated
December~2, 2026. Ma Yicen proves our results and generalizations, also
using AI, in a paper released December~3, 2026~\cite{ma}.
Ma's proof uses a curve in an auxiliary Hilbert space. Our proof uses a
plane curve.

\section{Invariant means and their barycenters}\label{sec:invariant-means}

Invariant means, which we now discuss, have previously been used to study uniformly Lipschitzian
mappings. In particular, Wi\'snicki~\cite{wisnicki} used barycenters of orbits to obtain a
H\"older retraction onto the common fixed point set of an amenable
semigroup when \(k<\sqrt{2}\). Here we vary the invariant mean itself.

A mean on a set \(D\) is a positive linear functional on
\(\ell^\infty(D;\mathbb R)\)
that takes the value \(1\) on the constant function \(1\).
Shift invariance means that deleting
the first term of the bounded sequence leaves its mean unchanged.
Fix a shift-invariant mean \(M\) on \(\N=\{1,2,\ldots\}\), also called a
Banach limit \cite[p.~309]{sucheston}.
For a bounded real sequence \(u=(u_n)_{n\geq1}\), its \(N\)th \emph{Ces\`aro average} is the
arithmetic mean of its first \(N\) terms, \(A_N(u)=N^{-1}\sum_{n=1}^{N}u_n\).
To obtain such a mean \(M\), take a weak-star cluster point, as
\(N\to\infty\), of the functionals \(A_N\) in the dual unit ball of
\(\ell^\infty(\N;\mathbb R)\). Such a point exists by the Banach--Alaoglu
theorem and is a mean, since positivity and the value on the constant
function \(1\) pass to the limit. Shifting \(u\) changes its
\(N\)-term average by at most \(2\norm{u}_\infty/N\), so the limiting
mean is shift-invariant. We write \(M_n u_n\) for \(M(u)\). In this notation, shift invariance reads
\(M_n u_{n+1}=M_n u_n\). Now,
\(\liminf_{n\to\infty}u_n \le M_n u_n \le \limsup_{n\to\infty}u_n\)~\cite{lorentz}.
In particular, if \(u_n\) converges, its mean equals its limit.
It may help to think of \(M_n u_n\) as a long-run average.
One can imagine taking the average of the first \(N\) terms and
letting \(N\) tend to infinity. The mean lets us carry out the same
argument even when these averages have no limit.

With \(T\) and \(K\) as in the statement of \resultref{Theorem}{thm:main}, fix \(z\in K\).
Each bounded function \(f:K\to\mathbb R\) gives a sequence
\((f(T^n z))_{n\geq1}\). Applying \(M\) to this sequence defines a mean
\(\mu\) on \(K\) by \(\mu(f)=M_n f(T^n z)\). We might call \(\mu\) an
\emph{orbit mean} because it averages the values of \(f\) along the orbit
of \(z\). Shift invariance gives
\(\mu(f\circ T)=M_n f(T^{n+1}z)=\mu(f)\). A mean with this property for
every bounded \(f\) is called \emph{\(T\)-invariant}, or just \emph{invariant}.
Since \(f\) is often a multivariable function, we write \(\mu_x f(x)=\mu(f)\)
to indicate that the mean is taken over \(x\).
For an example of an orbit mean, see Section~\ref{sec:baillon}, where the
successive iterates of \(0\) are the standard unit vectors \(e_1,e_2,\ldots\)
in \(\ell^2\).

For any mean \(\mu\) on \(K\), define its barycenter \(c\) and its
standard deviation \(r\) by
\begin{equation}\label{eq:barycenter}
   \ip{c}{h}=\mu_x\ip{x}{h}\quad (h\in H),
   \qquad r^2=\mu_x\norm{x-c}^2 .
\end{equation}
Boundedness of \(K\) and the Riesz representation theorem give \(c\in H\).
For every \(h\in H\), positivity gives
\(\ip{c}{h}\leq\sup_{x\in K}\ip{x}{h}\), whence \(c\in K\) by separation~\cite[p.~92, (2.1)]{wisnicki}.
The general closed convex hull statement appears in~\cite[p.~62, Lemma~2.1]{saeidi-naseri}.
For the mean of an orbit the same argument places \(c\) in the closed
convex hull of that orbit. Again, see the example in Section~\ref{sec:baillon}.

For \(a\in H\), write \(x-a=(x-c)+(c-a)\).
The cross term has mean zero by the defining property of \(c\), so
\begin{equation}\label{eq:variance}
   \mu_x\norm{x-a}^2=r^2+\norm{c-a}^2 .
\end{equation}
If \(\mu\) is \(T\)-invariant, then \eqref{eq:variance} with \(a=T^n c\)
and \eqref{eq:uniform} imply
\begin{equation}\label{eq:residual}
 r^2+\norm{T^n c-c}^2
 =\mu_x\norm{T^n x-T^n c}^2
 \leq k^2 r^2\qquad(n\geq1).
\end{equation}
\begingroup\emergencystretch=1em
Thus a sequence of invariant means with vanishing standard deviations
gives barycenters with vanishing fixed point residuals. We will also
control the distances between successive barycenters.\par\endgroup

\section{Proof of the Theorem}

The heart of the proof of \resultref{Theorem}{thm:main} is
\resultref{Proposition}{prop:contraction}. We begin by introducing the
concepts needed for that Proposition.

We start with any \(T\)-invariant mean \(\mu\) on \(K\) with barycenter
\(c\). For each fixed \(t\in[0,1]\), we move each point \(x\in K\) a
fraction \(t\) of the way toward \(c\). We then follow the orbit of each
of these new points.

For each \(n\), we take the barycenter, with respect to \(\mu\) over
\(x\), of the points \(T^n((1-t)x+tc)\). We denote this barycenter by
\(b_t(n)\). The same mean \(\mu\) is used for every \(n\) and every \(t\).

To illustrate, fix \(z\in K\) and let \(\mu\) be the orbit mean given
by \(\mu(f)=M_m f(T^m z)\). The table below shows two consecutive entries
in each row. Taking the mean \(M\) over \(m\) gives the barycenter
\(b_t(n)\) in the last column.

\begin{center}
\begin{minipage}{\linewidth}
\small
\setlength{\tabcolsep}{2pt}
\renewcommand{\arraystretch}{1.25}
\begin{tabular*}{\linewidth}{@{\extracolsep{\fill}}ccccc@{}}
\hline
\(t\) & Iterate & Entry at \(m\) & Entry at \(m+1\) & Barycenter \\
\hline
\(0\) & \(T^n\) & \(T^{n+m}z\) & \(T^{n+m+1}z\) & \(c=b_0(n)\) \\
\(0\) & \(T^{n+1}\) & \(T^{n+m+1}z\) & \(T^{n+m+2}z\) & \(c=b_0(n+1)\) \\
\hline
\(0<t<1\) & \(T^n\) & \(\orbitentry[z]{n}{m}\) & \(\orbitentry[z]{n}{m+1}\) & \(b_t(n)\) \\
\(0<t<1\) & \(T^{n+1}\) & \(\orbitentry[z]{n+1}{m}\) & \(\orbitentry[z]{n+1}{m+1}\) & \(b_t(n+1)\) \\
\hline
\(1\) & \(T^n\) & \(T^nc\) & \(T^nc\) & \(T^nc=b_1(n)\) \\
\(1\) & \(T^{n+1}\) & \(T^{n+1}c\) & \(T^{n+1}c\) & \(T^{n+1}c=b_1(n+1)\) \\
\hline
\end{tabular*}
\end{minipage}
\end{center}

Returning to an arbitrary \(T\)-invariant mean \(\mu\), for each fixed
\(t\) we obtain a mean \(\mu_t\) on \(K\) as follows.
Given a bounded real-valued function \(f\) on \(K\), we first take the
mean of its values in each row, using \(\mu\) over \(x\). We then take
the mean \(M\) of the resulting sequence over \(n\). As we shall see,
\(\mu_t\) is \(T\)-invariant and \(\mu_0=\mu\).

The question now is how to choose \(t\). This is where the plane curve
enters the argument. When \(k<\pi/2\) and the initial standard deviation
\(r\) is positive, we use this curve in the proof of
\resultref{Proposition}{prop:contraction} to find a mean \(\mu_t\) with
smaller standard deviation while controlling how far its barycenter moves.
When \(r=0\), \eqref{eq:residual} already gives \(Tc=c\).

The horizontal coordinate of the plane curve measures the
root-mean-square distance of the iterates from their respective barycenters.
The vertical coordinate measures the root-mean-square distance of those
barycenters from \(c\). At \(t=0\), every row has barycenter \(c\), so the
vertical coordinate is zero. At \(t=1\), every entry in the \(n\)th row
equals \(T^n c\), so the horizontal coordinate is zero. The curve therefore
starts on the horizontal axis and ends on the vertical axis.

We will show that the curve has length at most
\(kr\). \resultref{Lemma}{lem:curve} below shows it comes within
\(2kr/\pi\) of the origin. As we shall see in \eqref{eq:plane-radius},
the square of this distance is the sum of the variance of the new mean
and the square of the distance between the two barycenters.

\begin{proposition}\label{prop:contraction}
Suppose that \(T\) satisfies \eqref{eq:uniform} and let \(\mu\) be a
\(T\)-invariant mean with barycenter \(c\) and standard deviation \(r\).
There is a \(T\)-invariant mean with barycenter \(c'\) and standard
deviation \(r'\) such that
\begin{equation}\label{eq:step}
       (r')^2+\norm{c'-c}^2\leq (2kr/\pi)^2 .
\end{equation}
\end{proposition}

\begin{proof}[Proof of \resultref{Proposition}{prop:contraction}]
For \(t\in[0,1]\) and \((n,x)\in\N\times K\), set
\[
     F_t(n,x)=T^n\big((1-t)x+tc\big).
\]
By convexity, \(F_t(n,x)\) lies in \(K\) for every \(n\) and \(x\). This construction induces the mean
\(\mu_t(f)=M_n\big(\mu_x f(F_t(n,x))\big)\) on \(K\). The identity
\(T F_t(n,x)=F_t(n+1,x)\) and shift invariance of the outer mean give
\(\mu_t(f\circ T)=\mu_t(f)\). Moreover \(\mu_0=\mu\), since
\(\mu_x f(T^n x)=\mu(f)\) for each \(n\).

For each fixed \(n\), the barycenter \(b_t(n)\in K\) over \(x\) is
characterized by
\[
 \ip{b_t(n)}{h}=\mu_x\ip{F_t(n,x)}{h}\qquad(h\in H).
\]
Write \(W_t(n,x)=F_t(n,x)-b_t(n)\). Define \(p(t)=(u_t,v_t)\) in the
first quadrant of \(\mathbb R^2\) by
\[
 u_t=\bigl(M_n\mu_x\norm{W_t(n,x)}^2\bigr)^{1/2},\qquad
 v_t=\bigl(M_n\norm{b_t(n)-c}^2\bigr)^{1/2}.
\]
For each \(n\), \(b_t(n)\) is the barycenter of the \(n\)th row.
Taking the mean of these row barycenters over \(n\) gives \(c_t\), the
barycenter of \(\mu_t\). Thus
\[
   \ip{c_t}{h}=M_n\ip{b_t(n)}{h}\qquad(h\in H).
\]
Write \(r_t\) for the standard deviation of \(\mu_t\).
Applying \eqref{eq:variance} first at each fixed \(n\), then to
\(\mu_t\), gives
\begin{equation}\label{eq:plane-radius}
 \norm{p(t)}^2=u_t^2+v_t^2
   =M_n\mu_x\norm{F_t(n,x)-c}^2
   =r_t^2+\norm{c_t-c}^2.
\end{equation}
At \(t=0\), invariance of \(\mu\) gives \(b_0(n)=c\) and
\(\mu_x\norm{T^n x-c}^2=r^2\) for every \(n\), so \(p(0)=(r,0)\).
At \(t=1\), \(F_1(n,x)=T^n c=b_1(n)\), so \(p(1)=(0,v_1)\).

To bound the length of \(p\), fix \(s,t\in[0,1]\). For each fixed \(n\),
the barycenter over \(x\) of \(F_t(n,x)-F_s(n,x)\) is
\(b_t(n)-b_s(n)\) by linearity.
Subtracting this barycenter leaves \(W_t(n,x)-W_s(n,x)\). By the defining property
of the barycenter, \(\mu_x\ip{W_t(n,x)-W_s(n,x)}{b_t(n)-b_s(n)}=0\). Thus the cross term
has mean zero when we expand the square as in \eqref{eq:variance}, giving
\[
 \mu_x\norm{W_t(n,x)-W_s(n,x)}^2+\norm{b_t(n)-b_s(n)}^2=\mu_x\norm{F_t(n,x)-F_s(n,x)}^2.
\]
This identity holds for every \(n\). Taking its mean \(M_n\) gives
\[
 M_n\mu_x\norm{W_t(n,x)-W_s(n,x)}^2+M_n\norm{b_t(n)-b_s(n)}^2
 =M_n\mu_x\norm{F_t(n,x)-F_s(n,x)}^2.
\]
We bound the two terms on the left separately. For the first term,
expanding the squared difference and applying Cauchy--Schwarz gives
\[
 M_n\mu_x\norm{W_t(n,x)-W_s(n,x)}^2
 =u_t^2-2M_n\mu_x\ip{W_t(n,x)}{W_s(n,x)}+u_s^2
 \geq (u_t-u_s)^2.
\]
Here we use Cauchy--Schwarz for a positive semidefinite bilinear
form~\cite[Proposition~12.1, p.~114]{treves}. Averaging the inner product gives such a form
because both means preserve the nonnegativity of squared norms.
The same calculation for \(b_t(n)-c\) and \(b_s(n)-c\), with mean \(M_n\), gives
\(M_n\norm{b_t(n)-b_s(n)}^2\geq(v_t-v_s)^2\). Adding these two bounds and
using the averaged identity gives
\begin{align*}
 \norm{p(t)-p(s)}^2
 &\leq M_n\!\left(\mu_x\norm{W_t(n,x)-W_s(n,x)}^2+\norm{b_t(n)-b_s(n)}^2\right)\\
 &=M_n\mu_x\norm{F_t(n,x)-F_s(n,x)}^2\\
 &\leq k^2|t-s|^2\,\mu_x\norm{x-c}^2
  = k^2r^2|t-s|^2 .
\end{align*}
For each \(n\) and each \(x\in K\), the two inputs to \(T^n\) are
\(x+t(c-x)\) and \(x+s(c-x)\), so their difference is \((t-s)(c-x)\).
Applying \eqref{eq:uniform}, squaring, and taking the means gives the last
inequality. Thus each chord of \(p\) has length
at most \(kr\) times the length of its parameter interval. Summing over
any partition of \([0,1]\) gives \(\len(p)\leq kr\).
Since \(p(0)\) lies on the
horizontal axis and \(p(1)\) lies on the vertical axis,
\resultref{Lemma}{lem:curve} below gives a \(t\) with \(\norm{p(t)}\leq 2kr/\pi\).
Equation~\eqref{eq:plane-radius} gives \eqref{eq:step} for this \(\mu_t\).
\end{proof}

\begin{lemma}\label{lem:curve}
Let \(\gamma:[0,1]\to\mathbb R^2\) be a rectifiable continuous curve.
Suppose \(\gamma(0)\) lies on the horizontal axis and \(\gamma(1)\) lies
on the vertical axis. Then
\[
   \min_{0\leq t\leq1}\norm{\gamma(t)}
        \leq \frac{2}{\pi}\len(\gamma).
\]
\end{lemma}

\begin{proof}
Let \(m=\min_t\norm{\gamma(t)}\). If \(m=0\), the inequality is immediate.
Otherwise project the curve radially onto the circle of radius \(m\) centered
at the origin. Projection does not increase its length, and the projected
endpoints are a quarter-circle apart, so the original curve has length at
least \(\pi m/2\).
\end{proof}

\begin{proof}[Proof of \resultref{Theorem}{thm:main}]
Take any
\(T\)-invariant mean and apply \resultref{Proposition}{prop:contraction}
successively. Write \(c_j,r_j\) for the resulting barycenters and
standard deviations, starting at \(j=0\), and set \(q=2k/\pi<1\).
By \eqref{eq:step}, \(r_{j+1}\leq q r_j\) and
\(\norm{c_{j+1}-c_j}\leq q r_j\). Thus \(r_j\leq q^j r_0\), and for \(p\geq1\)
\[
    \norm{c_{j+p}-c_j}
        \leq r_0 \sum_{\ell=j}^{j+p-1} q^{\ell+1}
        \leq \frac{r_0 q^{j+1}}{1-q}.
\]
Thus \(c_j\) converges in norm to some \(c_*\in K\). Equation
\eqref{eq:residual} with \(n=1\) gives
\(\norm{Tc_j-c_j}\leq k r_j\to0\).
Continuity of \(T\) yields \(Tc_*=c_*\).
\end{proof}

\section{Equality in Baillon's example}\label{sec:baillon}

Baillon's map~\cite[Example~16.1]{topics} has uniform Lipschitz constant
exactly \(\pi/2\) and gives equality in the curve estimate in
\resultref{Proposition}{prop:contraction}.
The map \(B\) can be defined on either the entire closed unit ball of real \(\ell^2\)
or the part of the ball with nonnegative coordinates.
Let \(e_j\) be the \(j\)th standard unit vector, let \(S\) be the right shift,
and set \(\alpha=\pi/2\). Set \(B(0)=e_1\) and, for a unit vector \(u\), put
\[
    B(ru)=\cos(\alpha r)e_1+\sin(\alpha r)Su \qquad (0<r\leq1).
\]
Every image has norm one, and \(B\) agrees with \(S\) on the unit sphere.
Since \(S\) fixes only zero, \(B\) has no fixed point. Also
\(B^n=S^{n-1}B\). For \(r,s\in[0,1]\) and unit vectors \(u,v\),
orthogonality of \(e_1\) to the range of \(S\), standard trigonometric
identities, and the inequality \(\lvert\sin x\rvert\leq\lvert x\rvert\) give
\begin{align*}
 \norm{B(ru)-B(sv)}^2
 &=4\sin^2\!\big(\alpha(r-s)/2\big)
      +\sin(\alpha r)\sin(\alpha s)\norm{u-v}^2\\
 &\leq \alpha^2\big((r-s)^2+rs\norm{u-v}^2\big)
  =\alpha^2\norm{ru-sv}^2 .
\end{align*}
So \(B\) is uniformly Lipschitz with constant at most \(\alpha\). For fixed \(u\),
\(\norm{B(ru)-B(0)}/r=2\sin(\alpha r/2)/r\) tends to \(\alpha\)
as \(r\downarrow0\). Thus \(B\) is uniformly Lipschitz with constant \(\alpha=\pi/2\).

The orbit of \(0\) runs along the coordinate axes in the first orthant:
\(B^j0=e_j\) for \(j\geq1\). For a mean \(M\) constructed from the
Ces\`aro averages as in Section~\ref{sec:invariant-means} (paragraph~2),
the orbit mean \(\mu\) satisfies
\[
   \mu_x f(x)=\lim_{N\to\infty}\frac1N\sum_{j=1}^N f(e_j)
\]
whenever the limit exists.

The barycenter \(c\) is defined by
\[
   \ip{c}{h}=\mu_x\ip{x}{h}
   =\lim_{N\to\infty}\frac1N\sum_{j=1}^N\ip{e_j}{h}=0
   \qquad(h=(h_j)\in\ell^2),
\]
since \(\ip{e_j}{h}=h_j\to0\).
Thus \(c=0\), and since each \(e_j\) is a unit vector,
\[
   r^2=\mu_x\norm{x-c}^2
   =\lim_{N\to\infty}\frac1N\sum_{j=1}^N\norm{e_j-0}^2=1.
\]

With this orbit mean, the construction in \resultref{Proposition}{prop:contraction} gives
\[
 F_t(n,e_j)=\cos(\alpha t)e_{n+j}+\sin(\alpha t)e_n .
\]
For fixed \(n\), all these points have the same component
\(\sin(\alpha t)e_n\). The other component has barycenter zero by the
same calculation, since \(h_{n+j}\to0\) as \(j\to\infty\).
Thus \(b_t(n)=\sin(\alpha t)e_n\) and
\(W_t(n,e_j)=\cos(\alpha t)e_{n+j}\). The plane curve is exactly
\[
 p(t)=\bigl(\cos(\alpha t),\sin(\alpha t)\bigr),\qquad 0\leq t\leq1.
\]
It has length \(\pi/2\) and constant norm one. In particular,
\eqref{eq:plane-radius} gives equality in \eqref{eq:step} for every
\(\mu_t\) at \(k=\pi/2\).

\end{document}